\documentclass[11pt,a4paper]{article}
\usepackage[margin=25mm,top=23mm,bottom=23mm]{geometry}
\usepackage{float}
\usepackage{titling}
\posttitle{\par\end{center}\vskip 0.15em}
\postauthor{\end{tabular}\par\end{center}}
\postdate{\par\end{center}}
\usepackage{amsmath,amssymb,amsthm,booktabs,array}
\usepackage[T1]{fontenc}\usepackage{lmodern}\usepackage[unicode,hidelinks]{hyperref}
\usepackage{fancyhdr}
\newtheorem{theorem}{Theorem}\newtheorem{proposition}[theorem]{Proposition}
\newtheorem{corollary}[theorem]{Corollary}
\newcommand{\CC}{\mathbb C}\newcommand{\QQ}{\mathbb Q}
\newcommand{\PPa}{\mathcal P}\newcommand{\BB}{\mathcal B}\newcommand{\SSa}{\mathcal S}
\newcommand{\UU}{\mathcal U}\newcommand{\HH}{\mathcal H}
\newcommand{\Span}{\operatorname{span}}
\newcommand{\ii}{\mathrm i}
\newcommand{\doi}[1]{\href{https://doi.org/#1}{doi:\nolinkurl{#1}}}
\author{Takao Inou\'e\\[3pt]\small Faculty of Informatics, Yamato University, Suita, Osaka, Japan\\
\small\href{mailto:inoue.takao@yamato-u.ac.jp}{\nolinkurl{inoue.takao@yamato-u.ac.jp}}\quad
Correspondence: \href{mailto:takaoapple@gmail.com}{\nolinkurl{takaoapple@gmail.com}}}

\newcommand{\shorttitle}{Coincidence spaces and quantum logics}
\hypersetup{pdftitle={Coincidence spaces and quantum logics in dimension four},pdfauthor={Takao Inoué}}
\date{\small Preprint, version 3.2 \qquad November 23, 2026}
\title{Coincidence spaces and quantum logics of Hadamard, Cartan and Pauli matrices in dimension four}
\begin{document}
\maketitle
\begin{abstract}
Which matrix ingredients generate the same quantum logic? Using the Birkhoff--von Neumann interpretation of subspaces as propositions, we compare coincidence spaces for the \(D_4\) Cartan matrix \(C\), order-four Hadamard matrices \(H\), and 649 matrices \(M\) built from Pauli tensors and blocks. Exactly 38 choices of \(M\) give nonzero solutions of \(Mx=Cx\), and 110 give them for \(Hx=Mx\) with some \(H\); the lists are disjoint. Their nonzero solution spaces share only the all-ones line, yet generate the same ortholattice in the original \(\CC^4\): the subspaces defined over \(\QQ(\ii)\). Six solution lines suffice in each case and are minimal under meet and join. The equation \(Hx=Cx\) gives the eight-element logic \(MO_3\); fixed-\(H\) planar supports yield \(MO_1,MO_2,MO_3\). We explain the interpretations and axioms of these models. The generated ortholattice supplies a unitary invariant, while the bounded differences \(T=H-C,M-C,H-M\) supply its initial propositions through the zero spectral projections of \(T^*T\).
\end{abstract}
\noindent\textit{Keywords.} coincidence space, quantum logic, orthomodular lattice, Hadamard matrix, Cartan matrix, Pauli matrix, projective frame, invariant, spectral projection.

\noindent\textit{Mathematics Subject Classification (MSC2020).} Primary 03G12. Secondary 06C15, 05B20.

\section{Matrix ingredients and the logic they generate}
On which vectors do two matrices act in exactly the same way? Our starting point was a Hadamard matrix \(H\) and the Cartan matrix \(C\) of type \(D_4\). For which inputs \(x\) do we have \(Hx=Cx\)? Suppose the answer is a line \(L\). Then the statement \emph{the two matrices agree on \(x\)} says exactly that \(x\) lies on \(L\). In the interpretation of Birkhoff and von Neumann, such a space represents a proposition: the states in it make coincidence certain.

Now let \(M\) be built from Pauli matrices. Which \(M\)'s give a nonzero solution of \(Mx=Cx\)? Which give one of \(Hx=Mx\) for some \(H\)? \emph{No matrix appears on both lists.} Their nonzero solution spaces share only the all-ones line. Yet taking spans and intersections repeatedly produces \emph{exactly the same subspaces of \(\CC^4\)} in the original coordinates. This is stronger than an abstract lattice isomorphism. The resulting lattice provides a common invariant for these two constructions, although their exact solution spaces differ. Table~\ref{tab:plane-questions} illustrates the distinction for one plane.

\begin{table}[H]
\centering\small
\caption{Two ways the plane \(P=\{(a,b,a,b):a,b\in\CC\}\) can arise.}\label{tab:plane-questions}
\begin{tabular}{@{}>{\raggedright\arraybackslash}p{0.38\linewidth}
                     >{\raggedright\arraybackslash}p{0.25\linewidth}
                     >{\raggedright\arraybackslash}p{0.28\linewidth}@{}}
\toprule
Question & \(Hx=Mx\) & \(Mx=Cx\)\\
\midrule
Can \(P\) be the entire solution space of a single equation?
& \textbf{Yes.} Section~\ref{sec:hp} gives such a pair.
& \textbf{No.} Every nonzero kernel is a line (Theorem~\ref{thm:count}).\\[3pt]
Can \(P\) be obtained from the solution spaces by taking spans and intersections?
& \textbf{Yes.} \(P\) itself is already a solution space.
& \textbf{Yes.} Five solution lines suffice.\\
\bottomrule
\end{tabular}
\end{table}

To see what the operations in the second row of Table~\ref{tab:plane-questions} do, suppose two equations give distinct solution lines \(L_1\) and \(L_2\). An input satisfies both equations exactly when it lies in their intersection. There is also a least subspace containing both lines: the plane they span. If we take a nonzero vector from each line, their sum lies in that plane and on neither line. Thus even two initial propositions give us a further one, membership in the plane. Intersection and span are the logical meet and join in the subspace interpretation of Birkhoff and von Neumann \cite{bvn}.

The original equation \(Hx=Cx\) gives a finite example of the same passage from equations to propositions. Its six solution lines, together with zero and their common plane, already form an eight-element logic. In the two comparisons involving \(M\), the finite lists of solution spaces generate an infinite logic.

We use the generated logic to compare the \emph{matrix ingredients}: the prescribed Hadamard, Cartan and Pauli families, together with their allowed pairings. The construction rules are held fixed: form coincidence spaces, then take intersections, spans and orthogonal complements within their common support. Different ingredients can therefore be compared by the propositions they generate. There are infinitely many propositions in these two logics, but all the corresponding subspaces lie in the same four-dimensional complex vector space \(\CC^4\). Each proposition is obtained from the initial solution spaces by finitely many logical operations.

There is a precise invariant behind this comparison. Simultaneously changing coordinates by a unitary matrix transports every coincidence space and every logical operation. Thus the isomorphism class of the generated ortholattice is unchanged. Our two Pauli comparisons give more: their generated lattices are literally equal in the original coordinates. This invariant is not complete, since their exact kernels have different dimensions. The operator viewpoint also supplies each initial proposition directly: for \(T=A-B\), the positive operator \(T^*T\) has \(\ker T\) as its zero eigenspace. These two viewpoints are developed in Sections~\ref{sec:operators} and~\ref{sec:invariant}.

\section{Why subspaces are propositions, and which logic is meant}\label{sec:logic-background}
\subsection{The Birkhoff--von Neumann interpretation}\label{sec:interpretation}
A subspace is a geometric object; calling it a proposition requires an interpretation. In the quantum-logical interpretation developed by Birkhoff and von Neumann \cite[Secs.~6--11]{bvn}, a closed subspace represents a yes--no property of a system. Its nonzero vectors describe the pure states in which that property is certain. Subspace inclusion expresses implication: if \(U\subseteq V\), certainty of the property represented by \(U\) entails certainty of the property represented by \(V\). We use this interpretation for the coincidence properties supplied by matrices. All spaces here are finite-dimensional, so every subspace is closed.

Here is the projection formulation in modern notation \cite[Sec.~2.2.5]{nielsen-chuang}. Fix a nonzero space \(S\), the universe of states for the comparison, with its Hermitian inner product. A pure state is a ray \([x]=\CC x\), represented by a unit vector \(x\in S\). For a subspace \(U\subseteq S\), the orthogonal projection \(P_U\) defines a yes--no test, with probability of ``yes''
\[
             \Pr_x(U)=\langle x,P_Ux\rangle=\|P_Ux\|^2.
\]
It equals one precisely when \(x\in U\), and zero precisely when \(x\in S\cap U^\perp\). The subspace \(0\) represents the impossible property, and \(S\) the certain property. The zero vector is not a pure state. This interpretation motivates our algebraic semantics; the matrix calculations do not require an experimental implementation of the tests.

For a first example, take orthonormal vectors \(u,v\) and \(S=\Span_\CC\{u,v\}\). Let \(U=[u]\). On input \(u\) the property is certain; on input \(v\) its orthogonal alternative is certain. On input \(x=(u+v)/\sqrt2\), each outcome has probability \(1/2\). Thus neither alternative is certain in this state, although the test has exactly those two outcomes. In particular, \emph{not certain} and \emph{certainly orthogonal} have different meanings.

This distinction matters for our equations. For \(K=\ker(A-B)\), membership \(x\in K\) says exactly \(Ax=Bx\); every linear combination of coincidence vectors is again a coincidence vector. The orthogonal negation of this proposition is represented by \(S\cap K^\perp\), not by the set \(S\setminus K\). The latter describes ordinary failure of the equation but is generally not a subspace. A vector outside \(K\) can have a nonzero component in \(K\). We therefore interpret the equations as initial propositions and then combine them using the subspace operations, rather than ordinary set complementation.

\subsection{Connectives and their algebraic axioms}\label{sec:axioms}
For subspaces of a fixed support \(S\), the logical dictionary is
\[
\begin{array}{c|c|l}
\text{logical notation}&\text{subspace operation}&\text{meaning}\\ \hline
0&\{0\}&\text{impossible proposition}\\
1&S&\text{certain proposition on this support}\\
U\le V&U\subseteq V&\text{implication in the order sense}\\
U\wedge V&U\cap V&\text{greatest subspace contained in both}\\
U\vee V&U+V&\text{least subspace containing both}\\
\neg U&S\cap U^\perp&\text{orthogonal negation}
\end{array}
\]
In the implication order, the meet is the greatest proposition that implies both operands, whereas the join is the least proposition implied by both. The meet is certain exactly when both operands are certain. The join includes their superpositions: \([u]\vee[v]=S\), although \((u+v)/\sqrt2\) belongs to neither line. It is consequently not their set-theoretic union. The symbol \(1\) always denotes the chosen support, which may be a plane rather than all of \(\CC^4\).

For clarity, we give the algebraic axioms used throughout. An \emph{orthomodular lattice} is an algebra \((L,\wedge,\vee,\neg,0,1)\) satisfying the following identities for all \(a,b,c\in L\). This is the usual equational formulation; see \cite[p.~12]{chajda-langer}.
\begin{align}
a\wedge b&=b\wedge a,& a\vee b&=b\vee a,\nonumber\\
(a\wedge b)\wedge c&=a\wedge(b\wedge c),&
(a\vee b)\vee c&=a\vee(b\vee c),\label{eq:lattice-assoc}\\
a\wedge a&=a,&a\vee a&=a,\nonumber\\
a\wedge(a\vee b)&=a,&a\vee(a\wedge b)&=a,\label{eq:lattice-absorb}\\
a\wedge0&=0,&a\vee0&=a,\nonumber\\
a\wedge1&=a,&a\vee1&=1,\label{eq:lattice-bounds}\\
\neg\neg a&=a,&\neg(a\wedge b)&=\neg a\vee\neg b,\nonumber\\
\neg(a\vee b)&=\neg a\wedge\neg b,\label{eq:orthocomp}\\
a\wedge\neg a&=0,&a\vee\neg a&=1,\label{eq:excluded}\\
a\vee b&=a\vee\bigl((a\vee b)\wedge\neg a\bigr).
&&\label{eq:orthomodular}
\end{align}
Equations~\eqref{eq:lattice-assoc}--\eqref{eq:lattice-bounds} are the bounded-lattice laws. Define \(a\le b\) by \(a\wedge b=a\). The complement laws make \(\neg\) an order-reversing involution. Equation~\eqref{eq:orthomodular}, the \emph{orthomodular law}, is equivalently
\[
             a\le b\quad\Longrightarrow\quad b=a\vee(b\wedge\neg a).
\]
For subspaces \(U\subseteq V\subseteq S\), this is the orthogonal decomposition
\(V=U\oplus(V\cap U^\perp)\). It says how a larger proposition splits into a smaller one and the part orthogonal to it.

Every concrete logic in this paper satisfies the stronger \emph{modular law}
\begin{equation}\label{eq:modular}
 a\le c\quad\Longrightarrow\quad
 a\vee(b\wedge c)=(a\vee b)\wedge c.
\end{equation}
Indeed, if \(U\subseteq W\), any \(z\in(U+V)\cap W\) can be written \(z=u+v\) with \(u\in U\) and \(v=z-u\in V\cap W\). The reverse inclusion is immediate. This proves the modular law for subspaces; an operation-closed family inherits it. Combined with orthocomplementation, it implies the orthomodular law. Distributivity, in contrast, would require
\[
             a\wedge(b\vee c)=(a\wedge b)\vee(a\wedge c)
\]
without any order restriction. It fails in several of our smallest examples below. A distributive orthomodular lattice is a Boolean algebra.

\paragraph{Formulas, interpretations and validity.}
Use propositional variables \(p,q,\ldots\), constants \(0,1\), and connectives \(\wedge,\vee,\neg\). An interpretation \(v\) assigns lattice elements to variables and evaluates compound formulas by these operations; for example,
\(v(p\wedge\neg q)=v(p)\cap(S\cap v(q)^\perp)\).
A formula is valid in \(L\) if its value is \(1\) for every interpretation. An equation \(s=t\) is valid if the two terms have the same value for every interpretation. We also use the order consequence
\[
 \varphi\models_L\psi
 \quad\Longleftrightarrow\quad
 v(\varphi)\le v(\psi)\text{ for every interpretation }v\text{ in }L.
\]
For finitely many premises, replace \(v(\varphi)\) by their meet. This is an algebraic consequence relation; it is not the introduction of a material-implication connective. When generators are named by particular matrix equations, their interpretations are fixed to the corresponding kernels.

The displayed identities can be used as an equational axiom system, with the ordinary rules of reflexivity, symmetry, transitivity, substitution of terms, and replacement of equals within terms. These rules are sound in all the models under consideration. The paper studies particular algebras of propositions and their generation. It does not claim that these common axioms alone characterize the specific algebra \(\mathcal L_{\QQ(\ii)}\), or provide a new complete proof calculus for it. In particular, the excluded-middle identity \(p\vee\neg p=1\) holds, but certainty at a fixed state is not a Boolean truth assignment to every proposition, as the example in Section~\ref{sec:interpretation} shows.

\subsection{The finite logics \texorpdfstring{\(MO_1,MO_2,MO_3\)}{MO1, MO2, MO3}}\label{sec:mo-definition}
An \emph{atom} is a minimal nonzero lattice element; in our subspace realizations the atoms are lines. For \(k\ge1\), the notation \(MO_k\) denotes the following explicitly specified algebra:
\[
        MO_k=\{0,1,a_1,a'_1,\ldots,a_k,a'_k\}.
\]
All \(2k\) atoms are distinct, lie strictly between \(0\) and \(1\), and are incomparable. Negation exchanges \(a_j\) with \(a'_j\) and \(0\) with \(1\). For atoms \(r,s\),
\[
 r\wedge s=\begin{cases}r&r=s,\\0&r\ne s,\end{cases}
 \qquad
 r\vee s=\begin{cases}r&r=s,\\1&r\ne s.\end{cases}
\]
Operations involving the bounds are specified by the bounded-lattice axioms above. These rules determine the entire algebra, not only its number of elements. Each \(\{0,a_j,a'_j,1\}\) is a four-element Boolean algebra. Identifying the bounds of these \(k\) Boolean algebras, with no other identifications, is their \emph{horizontal sum}; see \cite[Definition~4]{chajda-langer}. Each pair is a Boolean context: within it the ordinary classical laws apply.

An elementary realization uses orthonormal vectors \(u,v\) in a plane \(E\). Take the first \(k\) rows of the following table and adjoin \(0,E\), for \(k=1,2,3\):
\begin{center}
\begin{tabular}{@{}cll@{}}\toprule
Context & First atom & Orthogonal partner in \(E\)\\\midrule
1 & \([u]\) & \([v]\)\\
2 & \([u+v]\) & \([u-v]\)\\
3 & \([u+\ii v]\) & \([u-\ii v]\)\\\bottomrule
\end{tabular}
\end{center}
Any two distinct lines in \(E\) meet in zero and span \(E\), giving exactly the operations just specified. Thus \(MO_1\) has four elements and is Boolean, \(MO_2\) has six, and \(MO_3\) has eight. The subscript counts complementary pairs, not the dimension of the support or the total number of propositions. These finite algebras use selected lines in a plane, not all lines of that plane. Their abstract structure does not specify the angles between different pairs; the angles in our matrix realizations are computed separately.

For \(k\ge2\), put \(a=a_1\), \(b=a_2\). Then
\[
 a\wedge(b\vee\neg b)=a,\qquad
 (a\wedge b)\vee(a\wedge\neg b)=0.
\]
This explicitly disproves distributivity while preserving excluded middle and non-contradiction. Also, \(a\wedge b=0\) does not make \(b\) the orthogonal negation of \(a\): distinct lines can be nonorthogonal. The modular law follows directly from the order: if \(a\le c\), either \(a=0\), \(c=1\), or \(a=c\). This verifies the modular and hence orthomodular axioms for every \(MO_k\).

\subsection{The infinite logic \texorpdfstring{\(\mathcal L_{\QQ(\ii)}\)}{L over Q(i)}}\label{sec:field-logic}
Put \(F=\QQ(\ii)=\{a+b\ii:a,b\in\QQ\}\), the field of Gaussian rationals. Define
\[
 \mathcal L_F=\mathcal L_{\QQ(\ii)}
   =\{\Span_\CC V:V\text{ is an }F\text{-linear subspace of }F^4\}.
\]
Equivalently, its elements are the actual complex subspaces of \(\CC^4\) that admit a basis with coordinates in \(F\). The notation does not describe an infinite-dimensional Hilbert space. Its bounds are \(0,\CC^4\); its meet, join and negation are intersection, sum and the standard Hermitian orthogonal complement.

For example, \([(1,0,0,0)]\), \([(1,\ii,0,0)]\), and the plane spanned by the first two coordinate vectors belong to \(\mathcal L_F\). The line \([(1,\sqrt2,0,0)]\) does not: any nonzero vector on it has ratio of second to first coordinate \(\sqrt2\notin F\). Thus \(\mathcal L_F\) is a proper subcollection of the full subspace lattice of \(\CC^4\), even though its members themselves contain complex vectors.

Here is why its operations stay inside that collection. Concatenating two \(F\)-bases computes a sum. Solving \(Au=Bv\) by row reduction over \(F\), for basis matrices \(A,B\), gives an \(F\)-basis of the intersection. Solving \(A^*x=0\) similarly computes an orthogonal complement, because complex conjugation preserves \(F\). These computations also show that the complex dimensions equal the corresponding dimensions over \(F\). Hence \(\mathcal L_F\) satisfies all the axioms above, including modularity.

It is countably infinite: there are only countably many finite matrices over \(F\), while the lines \([(1,t,0,0)]\), \(t\in F\), are all distinct. It has subspaces of dimensions \(0,1,2,3,4\); a longest strict chain therefore has five elements, for example
\[
 0<[e_1]<\Span_\CC(e_1,e_2)<\Span_\CC(e_1,e_2,e_3)<\CC^4.
\]
The infinitely many propositions occur at these finitely many dimension levels. In the coordinate plane \(E=\Span_\CC(e_1,e_2)\), the six lines in Section~\ref{sec:mo-definition} form a copy of \(MO_3\) when their complement is taken \emph{within \(E\)}. Globally, the complement of a line in \(\CC^4\) is a hyperplane. The full \(\mathcal L_F\) is consequently not a horizontal sum of four-element Boolean algebras. Its coordinate subspaces already form a sixteen-element Boolean context, indexed by all subsets of \(\{1,2,3,4\}\).

\begin{center}\small
\begin{tabular}{@{}lcccc@{}}\toprule
Logic & Elements & Atoms & Support used here & Distributive?\\\midrule
\(MO_1\)&4&2&complex plane&yes\\
\(MO_2\)&6&4&complex plane&no\\
\(MO_3\)&8&6&complex plane&no\\
\(\mathcal L_{\QQ(\ii)}\)&countably infinite&countably infinite&\(\CC^4\)&no\\\bottomrule
\end{tabular}
\end{center}
All four are modular ortholattices, hence orthomodular lattices. The finite cases are completely specified by their atom rules; \(\mathcal L_F\) is specified by its field, ambient space and subspace operations. These concrete descriptions add information that the common axioms alone do not supply.

\subsection{From initial equations to a generated logic}\label{sec:generated-definition}

For the precise statement, write \(K(A,B)=\ker(A-B)\) for the solution space of \(Ax=Bx\) in \(\CC^4\). We call it an \emph{exact kernel}. Its proposition holds on the ray \([x]=\CC x\) through a nonzero vector \(x\) exactly when \(Ax=Bx\). For a family of kernels let \(S\) be their sum, called their \emph{support}. Within \(S\), orthogonal negation assigns to a subspace the vectors in \(S\) perpendicular to it. With the standard Hermitian inner product the three operations are
\[
 U\wedge V=U\cap V,\qquad U\vee V=U+V,\qquad \neg_S U=S\cap U^\perp.
\]
The generated logic is the smallest family containing the exact kernels and the bounds \(0,S\) that is closed under these operations. Equivalently, start with these spaces and repeatedly adjoin the meet, join and relative complement of spaces already obtained; the union of all finite stages is the generated logic. Every member therefore has a finite expression in the initial propositions, even when there are infinitely many such members. This closure is algebraic, with no limit or topological closure operation.

Let \(\HH\) be all 768 labeled real sign Hadamard matrices of order four and \(\UU\) the family of 649 matrices defined in Section~\ref{sec:families}. In this paper \(H\) is unscaled: \(H^*H=4I_4\). Keep \(F=\QQ(\ii)\) and \(\mathcal L_F\) as in Section~\ref{sec:field-logic}.

\begin{theorem}[Comparison of the three equations]\label{thm:comparison}
\leavevmode\begin{enumerate}
\item The exact kernels \(K(H,C)\) form the eight-element ortholattice \(MO_3\) on their common support plane, with three complementary pairs of lines.
\item The sets of \(M\in\UU\) occurring in nonzero \(K(M,C)\) and in nonzero \(K(H,M)\) for some \(H\) have sizes 38 and 110 and are disjoint. Among nonzero exact kernel subspaces the two collections share just \([(1,1,1,1)^{\mathsf T}]\).
\item Each collection in (2) generates, in the same coordinates, the ortholattice \(\mathcal L_F\) of complex subspaces defined over \(F\). Each admits a generating set of six exact rays under meet and join. No five rays suffice under those two operations.
\end{enumerate}
\end{theorem}
With the interpretations and axioms now fixed, Part I gives the common operator construction, proves (2) and determines the six lines in (1). Part II proves their closure, gives independent six-ray certificates for (3), formulates the resulting invariant, and classifies the planar logics at fixed \(H\). In all 60 fixed-\(H\) realizations of \(MO_3\), its three orthogonal pairs are mutually unbiased bases. The quaternionic explanations of multiplicity and the detailed spectral classification belong to the companion paper \cite{kernel}. The present proof of the comparison uses elementary linear algebra, finite enumeration and projective incidence. The operator identities and unitary covariance are standard consequences included to make the construction and its invariance explicit.

\part{The geometry of coincidence spaces}
\section{Matrices and coordinates}\label{sec:families}
The outer vertices of the \(D_4\) diagram have indices \(1,3,4\) and the central vertex has index 2. Set
\[
 C=\begin{pmatrix}2&-1&0&0\\-1&2&-1&-1\\0&-1&2&0\\0&-1&0&2\end{pmatrix},
 \qquad K_M=\{x:Mx=Cx\}=\ker(M-C).
\]
Let \(I\) and \(O\) denote the \(2\times2\) identity and zero matrices, respectively. We use the three standard Pauli matrices \(X,Y,Z\) in the computational basis \cite[Sec.~2.1.3]{nielsen-chuang},
\[
 X=\begin{pmatrix}0&1\\1&0\end{pmatrix},\quad
 Y=\begin{pmatrix}0&-\ii\\\ii&0\end{pmatrix},\quad
 Z=\begin{pmatrix}1&0\\0&-1\end{pmatrix},\qquad Q=\{I,X,Y,Z\}.
\]
A block word \(ABDE\) lists the two blocks in the top row and then the two in the bottom row. The order of the coordinates, the sign of \(Y\), and the phase convention are fixed. The solution spaces depend on the position of \(C\) relative to these matrices.

With \(\otimes\) the matrix Kronecker product, put
\[
 \PPa=\{\pm U\otimes V:U,V\in Q\},\qquad
 \BB=\left\{\begin{pmatrix}A&B\\D&E\end{pmatrix}:A,B,D,E\in Q\cup\{O\}\right\},
 \qquad \UU=\PPa\cup\BB .
\]
In \(U\otimes V\) the \(jk\) block is \(u_{jk}V\). In \(\BB\) every block can be chosen separately. In particular, \(\BB\) includes singular and non-Hermitian matrices. Write \(\SSa=\PPa\cap\BB\).
\begin{proposition}
The overlap is \(\SSa=\{I\otimes V,X\otimes V:V\in Q\}\). The three disjoint pieces \(\PPa\setminus\SSa,\SSa,\BB\setminus\SSa\) have sizes \(24,8,617\).
\end{proposition}
\begin{proof}
An outer \(I\) or \(X\) gives two copies of \(V\) and two zero blocks. Negating the tensor gives a block \(-V\) outside the alphabet. An outer \(Z\) gives opposite nonzero blocks, and an outer \(Y\) gives blocks with opposite imaginary phases. Neither signed choice has both blocks in the alphabet. The 16 unsigned tensors are trace-orthogonal, and the four block positions distinguish all \(5^4\) choices.
\end{proof}
To keep the provenance of each solution, form the operator
\[
 \mathcal D=\bigoplus_{M\in\UU}(M-C)
 \quad\text{on}\quad \bigoplus_{M\in\UU}\CC^4.
\]
The common matrices appear once. Its kernel is the direct sum of the labeled \(K_M\). Comparing the directions in a single \(\CC^4\) then identifies different labels that define the same line. This distinction disappears at the level of linear spans: each full family spans \(M_4(\CC)\), since the tensors give a basis and the block family allows a single nonzero Pauli block in every position.

The overlap itself spans a unital \(C^*\)-algebra. Its elements are precisely \(\left(\begin{smallmatrix}A&B\\B&A\end{smallmatrix}\right)\) with \(A,B\in M_2(\CC)\). Restriction to \((v,v)\) and \((v,-v)\) identifies this algebra with \(M_2(\CC)\oplus M_2(\CC)\), by sending the block matrix to \((A+B,A-B)\).

\section{From bounded difference operators to propositions}\label{sec:operators}
All three comparisons have the same operator form. On the finite-dimensional Hilbert space \(\CC^4\), set
\[
 T_{A,B}=A-B,\qquad G_{A,B}=T_{A,B}^*T_{A,B},
 \qquad (A,B)=(H,C),(M,C),(H,M).
\]
Every such difference is a bounded linear operator, with
\(\|T_{A,B}\|\le\|A\|+\|B\|\). It is generally neither Hermitian nor normal. Passing to \(G_{A,B}\) retains the coincidence space while providing a positive Hermitian operator. For a positive operator \(G\), let \(E_0(G)\) denote the orthogonal projection onto its zero eigenspace, taking \(E_0(G)=0\) when \(G\) is invertible. In this section \(T\) denotes an arbitrary difference and \(G_T=T^*T\). The zero spectral projection below is the yes--no proposition of Section~\ref{sec:interpretation}: it is certain precisely on coincidence states.

\begin{proposition}[The coincidence projection]\label{prop:operator}
Let \(K=\ker T\), and let \(P_K\) be its orthogonal projection. Then
\begin{align*}
 x^*G_Tx&=\|Tx\|^2, & \ker G_T&=K,\\
 \CC^4&=K\oplus K^\perp, & Tx&=T(I_4-P_K)x,\\
 P_K&=E_0(G_T)=I_4-T^\dagger T, & Tx=0&\ \Longleftrightarrow\ P_Kx=x,
\end{align*}
where \(T^\dagger\) is the Moore--Penrose inverse. Moreover \(P_K\) belongs to the unital \(C^*\)-algebra generated by \(T\).
\end{proposition}
\begin{proof}
The first identity gives equality of the kernels. The orthogonal decomposition exists because a finite-dimensional kernel is closed, and \(TP_K=0\). The Penrose equations show that \(T^\dagger T\) is a Hermitian idempotent with kernel \(\ker T\), proving the projection formula \cite{penrose}. Finally, the spectral theorem gives the finite polynomial expression
\[
 E_0(G_T)=\prod_{\substack{\lambda\in\sigma(G_T)\\\lambda>0}}
       (I_4-\lambda^{-1}G_T).
\]
The product is over distinct positive eigenvalues, with empty product \(I_4\). It belongs to the unital algebra generated by \(G_T\), hence to that generated by \(T,T^*\).
\end{proof}

Thus each equation supplies a projection representing the proposition that its two matrices agree on the input. The scalar \(x^*G_Tx=\|Ax-Bx\|^2\) measures the discrepancy on that input. The following operations describe how these propositions combine; they need not produce differences belonging to the original matrix alphabets.

\begin{proposition}[Logical operations from positive operators]\label{prop:operator-logic}
For any finite family of differences \(T_j\),
\[
 \ker\Bigl(\sum_j T_j^*T_j\Bigr)=\bigcap_j\ker T_j.
\]
Fix a support \(S\), and let \(p_U,p_V\) be the orthogonal projections on \(S\) onto subspaces \(U,V\subseteq S\). With \(E_{0,S}\) computed on \(S\),
\begin{align*}
 p_{U\wedge V}&=E_{0,S}(2I_S-p_U-p_V),\\
 p_{U\vee V}&=I_S-E_{0,S}(p_U+p_V),\\
 p_{\neg_S U}&=I_S-p_U.
\end{align*}
Consequently the projection onto every member of the generated logic lies in the unital \(C^*\)-algebra on \(S\) generated by the initial kernel projections.
\end{proposition}
\begin{proof}
The quadratic form of the sum is \(\sum_j\|T_jx\|^2\), which vanishes precisely when every term vanishes. For the meet, apply this fact to the projections \(I_S-p_U,I_S-p_V\). For the join, the kernel of \(p_U+p_V\) is the common orthogonal complement of \(U,V\) in \(S\). The final assertion follows by induction on logical expressions, because zero spectral projections of positive elements of a finite-dimensional unital \(C^*\)-algebra are polynomials in those elements.
\end{proof}

The support in these formulas is essential. In ambient coordinates the relative negation is represented by \(P_S-P_U\); it is \(I_4-P_U\) only when \(S=\CC^4\). In particular the root-plane logic uses \(P_W-P_U\). The identities
\[
 U\vee\neg_S U=S,\qquad U\wedge\neg_S U=0
\]
recover the excluded-middle and non-contradiction axioms of Section~\ref{sec:axioms}. For \(0<U<S\), the four subspaces \(0,U,\neg_S U,S\) form the Boolean algebra \(MO_1\). As the superposition example in Section~\ref{sec:interpretation} shows, these identities do not assert that every vector belongs to one of the two complementary subspaces.

\begin{proposition}[The coefficient field of a projection]\label{prop:rational-projection}
For \(F=\QQ(\ii)\), a subspace \(K\subseteq\CC^4\) is defined over \(F\) if and only if \(P_K\in M_4(F)\).
\end{proposition}
\begin{proof}
If the columns of a full-column-rank matrix \(B\) in \(M_{4,r}(F)\) form a basis of \(K\), then
\[
 P_K=B(B^*B)^{-1}B^*\in M_4(F),
\]
since conjugation preserves \(F\). The case \(K=0\) gives \(P_K=0\). Conversely the columns of a projection in \(M_4(F)\) span its range and contain a basis over \(F\).
\end{proof}
Thus the lattice of \(F\)-defined subspaces, denoted \(\mathcal L_F\) below, is identified with the projections
\(\{P\in M_4(F):P=P^*=P^2\}\), equipped with the logical operations above. It also explains why Gaussian-rational arithmetic suffices to compute the coincidence propositions, even when positive eigenvalues of \(T^*T\) are irrational.

There is a quantitative refinement of the same construction. If \(T\ne0\) and \(\lambda_-,\lambda_+\) are the least and greatest positive eigenvalues of \(G_T\), then
\[
 \lambda_-\,\operatorname{dist}(x,K)^2
 \le \|Tx\|^2
 \le \lambda_+\,\operatorname{dist}(x,K)^2.
\]
Indeed \(x-P_Kx\in K^\perp\), and the restriction of \(G_T\) to that space is positive definite. Thus the kernel specifies exact coincidence, while the positive spectrum measures discrepancy away from it. These are standard spectral bounds. A systematic comparison of the positive spectra is a further question beyond the generated-logic invariant studied here.

\section{Hadamard and Cartan: the six lines}\label{sec:hc}
Let \(J=\{1,3,4\}\), \(W=\{x\in\CC^4:x_2=0,\ x_1+x_3+x_4=0\}\), and for \(\{i,j,k\}=J\) put
\[
 S_i=[e_j-e_k],\qquad L_i=[2e_i-e_j-e_k].
\]
The complete list of exact kernels is \(0,W,S_i,L_i\). For each prescribed \(S_i\) the multiplicity is 28, for each \(L_i\) it is four, and \(W\) occurs four times. The remaining 668 matrices give zero.

To see confinement to \(W\), start with a rational vector in the kernel. With \(s=x_1+x_3+x_4\) and \(y=x_2\), the identity \(\|Cx\|^2-\|Hx\|^2=(s-4y)^2-13y^2\) forces \(s=y=0\). Row reduction over \(\QQ\) supplies a rational basis for the complex kernel. On \(W\), \(Cx=2x\), and each row of \(Hx\) takes value zero or twice an outer coordinate with either sign. The resulting nontrivial constraints individually say \(x_i=0\) or \(x_j=x_k\), giving exactly the stated candidate lines. Occurrence and multiplicity can be checked by taking the reduced row echelon form of each of the 768 differences; the exact algorithm is supplied as \texttt{root\_kernels.py}. The signed-frame proof in \cite{kernel} explains the two multiplicities.

\paragraph{An explicit coincidence projection.}
Let \(J_4\) be the all-ones matrix and take the sign Hadamard matrix \(H_0=2I_4-J_4\). Write \(u=(1,0,1,1)^{\mathsf T}\). Direct subtraction gives
\[
 T_0=H_0-C=-uu^*-e_2e_2^*,\qquad
 G_{T_0}=3uu^*+e_2e_2^*.
\]
Its kernel is exactly \(W\), and
\[
 P_W=I_4-\tfrac13uu^*-e_2e_2^*,\qquad
 \|(H_0-C)x\|^2=3|x_1+x_3+x_4|^2+|x_2|^2.
\]
The two positive eigenvalues of \(G_{T_0}\) are \(1,9\). This illustrates the passage from a prescribed matrix pair to a proposition and to a measure of discrepancy without altering the finite logic on \(W\).

\section{Pauli and Cartan: exact directions}
\begin{theorem}\label{thm:count}
Exactly 38 distinct matrices have a nonzero \(K_M\), always of dimension one. The labeled contributions to \(\dim\ker\mathcal D\) are \(2+1+35\). As sets of directions, the tensor and block families have sizes 3 and 21, with unique common line \(\CC(1,1,1,0)^{\mathsf T}\).
\end{theorem}
\noindent Table~\ref{tab:all} records every nonzero kernel. The common line occurs for three block matrices. One of the three is also the tensor \(X\otimes Z\).

\noindent\textit{Verification of Theorem~\ref{thm:count}.}
For each signed tensor and each of the \(5^4\) block words, form \(N=M-C\) over \(\QQ(\ii)\). Discard the row if \(\det N\ne0\). For each remaining \(N\), row reduction gives three pivots. Divide its null vector by the first nonzero entry and group equal tuples. The block column sums to 36, and the tensor column to 3. Subtracting the one common matrix gives 38. The accompanying \texttt{cartans.py} implements these steps with exact arithmetic. The CSV supplies every matrix label, determinant and kernel for independent checking.\hfill\(\square\)

\section{Hadamard and Pauli: a norm certificate}\label{sec:hp}
\begin{theorem}\label{thm:norm}
If \(P\in\PPa\) and \(H\in\HH\), then \(\ker(H-P)=0\). For \(M=\left(\begin{smallmatrix}A&B\\D&E\end{smallmatrix}\right)\in\BB\), a nonzero solution requires all four blocks to be nonzero. In that case set \(T=B^*A\). The coincidence space is exactly
\[
 \left\{\binom{u}{Tu}:\ (D-ET)u=0,\quad
 H\binom{u}{Tu}=2\binom{Au}{Du}\right\}.
\]
In particular its dimension is at most two.
\end{theorem}
\begin{proof}
For \(x\ne0\), \(\|Hx\|=2\|x\|\), whereas \(\|Px\|=\|x\|\). For a block matrix and \(x=(u,v)\), the triangle inequality and Cauchy's inequality give
\[
 \|Mx\|^2 \le 2(\|u\|+\|v\|)^2\le4(\|u\|^2+\|v\|^2).
\]
A nonzero coincidence forces equality throughout and hence \(\|u\|=\|v\|>0\). Each block must attain the norm of its input, excluding a zero block. Equality in both triangle inequalities, with equal summand norms, now gives \(Au=Bv\) and \(Du=Ev\). Since \(B\) is unitary, \(v=Tu\). Substitution yields the system and its converse.
\end{proof}
\begin{center}\small
\begin{tabular}{@{}lrrrr@{}}\toprule
Family of \(M\) & Pairs & Nullity 0 & Nullity 1 & Nullity 2\\\midrule
Tensor only & 18,432 & 18,432 & 0 & 0\\
Common & 6,144 & 6,144 & 0 & 0\\
Block only & 473,856 & 470,556 & 3,224 & 76\\\midrule
Union & 498,432 & 495,132 & 3,224 & 76\\\bottomrule
\end{tabular}
\end{center}
The table uses exact Gaussian-integer minors. Generate all ordered choices of four orthogonal sign rows: there are \(16\cdot6\cdot4\cdot2=768\). Take each distinct \(M\), compute \(\det(H-M)\), and check smaller minors when it vanishes. The two-variable system of Theorem~\ref{thm:norm} independently reproduces the nullity distribution.

For a plane example, take
\[
 H=\begin{pmatrix}1&1&1&-1\\1&1&-1&1\\1&-1&1&1\\-1&1&1&1\end{pmatrix},
 \qquad M=\begin{pmatrix}I&I\\I&I\end{pmatrix}.
\]
Here \(T=I\) and \(\ker(H-M)=\{(u,u):u\in\CC^2\}\). For the familiar Sylvester matrix \(H_2\otimes H_2\), \(H_2=\left(\begin{smallmatrix}1&1\\1&-1\end{smallmatrix}\right)\), exactly four block words give nonzero kernels. Reading blocks row by row, \(\mathtt{IXXI}\) and \(\mathtt{ZXXI}\) give \([(1,0,0,1)]\), while \(\mathtt{IZZI}\) and \(\mathtt{XZZI}\) give \([(-1,-1,-1,1)]\), where brackets denote complex span.

\section{Disjoint matrix families with one common kernel}\label{sec:separation}
Define \(\mathcal A_C=\{M\in\UU:K(M,C)\ne0\}\) and \(\mathcal A_H=\{M\in\UU:K(H,M)\ne0\text{ for some }H\in\HH\}\). Write \(\mathcal R_C,\mathcal R_H\) for the corresponding collections of distinct nonzero exact subspaces, counting a repeated subspace once.

\begin{proposition}\label{prop:separate}
The sets \(\mathcal A_C,\mathcal A_H\) have sizes 38 and 110, with empty intersection. The collection \(\mathcal R_C\) consists of 23 lines, and \(\mathcal R_H\) of 27 lines and five planes. Their only common element is the all-ones line.
\end{proposition}
\begin{proof}
Every admissible \(M\) has operator norm at most 2 by Theorem~\ref{thm:norm} and its proof. Thus \(4I_4-M^*M\) is positive semidefinite. For the 38 matrices represented in Table~\ref{tab:all}, its determinants are distributed as follows:
\[
\begin{array}{c|rrrrr}
\det(4I_4-M^*M)&4&25&64&81&144\\ \hline
\text{number of matrices}&4&14&10&9&1
\end{array}
\]
All are positive, hence all 38 norms are strictly less than 2. Every \(M\in\mathcal A_H\) attains norm 2 on a coincidence vector. This proves disjointness. To count \(\mathcal A_H\), mark each column \(M\) in the rank enumeration of Section~\ref{sec:hp} containing a pair of positive nullity. Exactly 110 columns are marked, leaving 501 matrices in neither family.

To compare exact subspaces, normalize each line vector by its first nonzero coordinate. For the planes use the graph description in Theorem~\ref{thm:norm}, or the unique reduced row echelon form of a transposed basis. Remove duplicate keys separately in each family, including dimension in the key. Intersecting the resulting lists gives precisely \((1,1,1,1)\). The additional script \texttt{separation.py} computes the label counts independently by determinants and checks the intersection against the exact kernel tables. For a direct witness, the block word \(\mathtt{OZOI}\) gives this kernel for \(M-C\); for \(H-M\) take \(\mathtt{IXZZ}\) and
\[
 H=\begin{pmatrix}1&1&1&-1\\1&1&-1&1\\1&-1&1&1\\1&-1&-1&-1\end{pmatrix}.
\]
The comparison is between exact subspaces: lines contained strictly in one of the five planes are not counted as matches with that plane.
\end{proof}

One consequence is that no admissible triple has a nonzero vector satisfying \(Hx=Cx=Mx\). The common all-ones ray is realized by two different choices of \(M\). On that line the solution space alone cannot identify the matrix that produced it. We now take all the solution spaces for each equation and ask what further subspaces their spans and intersections produce.

\part{Finite and infinite logics of coincidence}
\section{The finite logic on the root plane}
In Section~\ref{sec:hc} the six lines, the zero subspace and the plane \(W\) already exhaust the answer to the original equation. Any two distinct lines meet in zero and span \(W\); the Hermitian orthogonal partner of \(S_i\) within \(W\) is \(L_i\). Thus the abstract rules of Section~\ref{sec:mo-definition} hold with top \(1=W\), atoms \(S_1,L_1,S_3,L_3,S_4,L_4\), and negation exchanging \(S_i,L_i\). These are precisely three four-element Boolean algebras with their bounds identified, the eight-element orthomodular lattice \(MO_3\). The join, meet and relative complement act as disjunction, conjunction and orthogonal negation.
For three distinct atoms \(a,b,c\), \(a\wedge(b\vee c)=a\) but \((a\wedge b)\vee(a\wedge c)=0\). The model therefore already detects failure of distributivity. Since \(W,S_i,L_i\) all have rational bases, this configuration lies inside the infinite lattice identified below. Its top is \(W\), and its negation is the ambient Hermitian complement followed by intersection with \(W\).

\section{The same infinite logic from two families}
\subsection{A generating frame for the Pauli--Cartan equation}
We now prove that the infinite algebra \(\mathcal L_F\), defined and interpreted in Section~\ref{sec:field-logic}, is generated by the coincidence propositions. Scalar extension from \(F\) to \(\CC\) preserves sums, intersections and dimension by row reduction over \(F\); compare \cite[Lemma 3.5]{czedli}. The certificates below use meet and join alone, which already reach a family closed under orthogonal negation.
\begin{theorem}\label{thm:lattice}
The block kernels generate exactly \(\mathcal L_F\). Six suffice, with block words
\[
 \mathtt{OZZO},\quad \mathtt{ZOZI},\quad \mathtt{OOZI},\quad
 \mathtt{OZOI},\quad \mathtt{ZZOI},\quad \mathtt{YOOO}.
\]
\end{theorem}
\begin{proof}
Every kernel is defined over \(F\), giving the upper inclusion. For the reverse inclusion, let \(w_j\) be column \(j\) of the unimodular integral matrix
\[
 G=\begin{pmatrix}1&1&-1&1\\1&1&-2&1\\1&2&-3&1\\0&0&0&1\end{pmatrix}.
\]
The first four listed kernels are \([w_1],\ldots,[w_4]\), where \([w]=\CC w\). The fifth is \([w_1+w_2+w_3+w_4]\). In the coordinates given by \(G^{-1}\), these five points form the standard projective frame. For the sixth line take \(v=(2,2+2\ii,1+\ii,1+\ii)^{\mathsf T}\). Direct multiplication gives
\[
  G^{-1}v=(2,-1-3\ii,-2\ii,1+\ii)^{\mathsf T}.
\]
In the affine chart with first coordinate 1 the second \emph{affine} coordinate of this point is \(-\ii\).

Here are the incidence operations that recover the entire field. The coordinate points give the affine origin and the three directions at infinity. Projecting the frame point \((1,1,1)\) parallel to coordinate planes gives the three axis units. The same projection of the sixth point produces the scalar \(-\ii\) on one axis. In each coordinate plane, the line through the two axis units supplies the direction of slope \(-1\), which transfers scalars between axes. The origin and the unit square supply the direction of slope \(+1\), which also permits negation.

Given axis scalars \(a,b\), horizontal and vertical lines give \((a,b)\). The line of slope \(-1\) through this point meets the first axis at \(a+b\). The line through the origin and \((1,b)\) meets the vertical \(x=a\) at \((a,ab)\). If \(b\ne0\), intersecting the same line with \(y=1\) gives \(x=1/b\). All parallels here are joins with constructed points at infinity. This is the usual projective arithmetic \cite{vonstaudt}. Thus the axis scalars contain \(F\). Coordinate planes assemble any affine triple in \(F^3\). Joining the origin to such a point gives its direction at infinity, yielding every \(F\)-rational projective point. Their finite spans give \(\mathcal L_F\). Finally \(G\) is defined over \(F\), so returning to the original coordinates preserves this lattice.
\end{proof}

\subsection{A generating frame for the Hadamard--Pauli equation}
\begin{theorem}\label{thm:global}
Allowing all \(H\) and \(M\) in the same ambient \(\CC^4\) yields 27 distinct raw kernel lines and five distinct raw planes. Their meet--join closure is precisely the complex realizations of the subspaces over \(F=\QQ(\ii)\); it is already closed under Hermitian negation.
\end{theorem}
\begin{proof}
Proposition~\ref{prop:separate} gives the exact kernel counts. The following six kernel rays certify the closure. Each sign string gives the rows of \(H\) in order, and the second column is the block word for \(M\).
\begin{center}\small
\begin{tabular}{@{}lll@{}}\toprule
Rows of \(H\)& Word & Kernel generator\\ \midrule
\texttt{++++/+-+-/-++-/--++}&\texttt{ZXZX}&\((0,1,-1,0)\)\\
\texttt{++++/++--/-+-+/+--+}&\texttt{IZZI}&\((0,1,0,-1)\)\\
\texttt{++++/++--/+--+/+-+-}&\texttt{XXZZ}&\((0,1,0,1)\)\\
\texttt{++++/++--/+--+/+-+-}&\texttt{XZXZ}&\((1,0,0,-1)\)\\
\texttt{++++/++--/-+-+/+--+}&\texttt{XZXZ}&\((1,-1,-1,-1)\)\\
\texttt{++++/--++/+-+-/-++-}&\texttt{YIIY}&\((1,-1,\ii,\ii)\)\\\bottomrule
\end{tabular}
\end{center}
The rational matrix
\[
 R=\tfrac12\begin{pmatrix}0&0&-2&0\\1&-1&-1&1\\-1&-1&-1&-1\\2&0&0&0\end{pmatrix}
\]
takes the first four points to the coordinate axes, the fifth to \([1:1:1:1]\), and the sixth to \([1:\ii:1:\ii]\). A projective frame constructs the prime field on the axes by joins and meets; projecting the sixth point supplies \(\ii\). The explicit addition, multiplication and inverse constructions in the proof of Theorem~\ref{thm:lattice} now recover all \(F\)-points and their spans. All raw kernels are \(F\)-defined; sums, intersections and orthogonal complements preserve that property. This proves equality.
\end{proof}

\subsection{Optimality for line generators}
\begin{proposition}
No five one-dimensional members of \(\mathcal L_F\) generate \(\mathcal L_F\) under sums and intersections.
\end{proposition}
\begin{proof}
If the lines fail to span \(F^4\), all generated members lie in a proper subspace. Otherwise choose four independent ones and use them as coordinate axes. If a coordinate of the fifth point vanishes, all five split along the corresponding axis and its coordinate hyperplane. Split subspaces are closed under sums and intersections, and omit a line joining components diagonally. If all coordinates are nonzero, a diagonal \(F\)-linear automorphism makes the fifth point \([1:1:1:1]\). The five points now lie in the lattice defined over the proper subfield \(\QQ\), which omits \([1:\ii:0:0]\). The same argument covers fewer generators by adjoining points.
\end{proof}
Cz\'edli proves five-generator results for unrestricted subspaces over one- or two-generated fields \cite{czedli}. The restriction to lines is essential to the preceding proposition. The specific content of Theorem~\ref{thm:lattice} is the realization of a minimum line-generating set as kernels of the six displayed Pauli block differences.

For the block family, \(\mathcal L_F\) is countably infinite and closed under the standard Hermitian orthogonal complement, because conjugation preserves \(F\). It is therefore also a modular ortholattice. Adding the two tensor-only directions cannot enlarge it.

Together these arguments prove Theorem~\ref{thm:comparison}. In particular equality holds in the given coordinates, without conjugating the family for one equation to the family for the other. The rational matrices in the two frame proofs merely provide certificates for the same embedded lattice. Its countability follows because every subspace has a finite basis over the countable field \(F\), and it contains infinitely many lines \([(1,t,0,0)]\) with \(t\in F\).

\section{Generated logic as an invariant of the ingredients}\label{sec:invariant}
An equation family \(\mathcal E\subseteq M_4(\CC)\times M_4(\CC)\) records the allowed pairings of matrix ingredients. Set
\[
 \mathcal K(\mathcal E)=\{\ker(A-B):(A,B)\in\mathcal E\},\qquad
 S_{\mathcal E}=\sum_{K\in\mathcal K(\mathcal E)}K.
\]
Denote by \(\mathfrak L(\mathcal E)\) the ortholattice generated by these kernels in \(S_{\mathcal E}\). The materials alone do not determine it: the pairing rule, normalization and relative positions of the matrices are also part of the construction. For the three families in this paper, Theorem~\ref{thm:comparison} gives
\[
\begin{array}{c|c|c}
 \mathcal E & S_{\mathcal E} & \mathfrak L(\mathcal E)\\ \hline
 \{(H,C):H\in\HH\} & W & MO_3\\
 \{(M,C):M\in\UU\} & \CC^4 & \mathcal L_F\\
 \{(H,M):H\in\HH,\ M\in\UU\} & \CC^4 & \mathcal L_F
\end{array}
\]
The first row refers to the embedded eight-element root-plane logic, not just its abstract name. All \(H\)'s are pooled in the third row.

\begin{proposition}[Unitary covariance and invariance]\label{prop:invariance}
For a unitary matrix \(U\), let
\(\mathcal E^U=\{(UAU^*,UBU^*):(A,B)\in\mathcal E\}\). Then
\[
 S_{\mathcal E^U}=US_{\mathcal E},\qquad
 \mathfrak L(\mathcal E^U)=\{UL:L\in\mathfrak L(\mathcal E)\}.
\]
The map \(L\mapsto UL\) is an ortholattice isomorphism. Hence the isomorphism class of \(\mathfrak L(\mathcal E)\) is an invariant under simultaneous unitary equivalence of equation families.
\end{proposition}
\begin{proof}
The identity \(UAU^*-UBU^*=U(A-B)U^*\) gives
\(\ker(UAU^*-UBU^*)=U\ker(A-B)\). Unitary transport preserves sums, intersections and relative orthogonal complements. Applying it, and then its inverse, to the least closed families proves equality. Equivalently, the positive operators and their coincidence projections transform as
\[
 G_{UTU^*}=UG_TU^*,\qquad P_{UK}=UP_KU^*.
\]
\end{proof}
The embedded collection is therefore \emph{covariant}; it need not remain literally fixed under an arbitrary unitary. An arbitrary invertible change of coordinates preserves meets and joins but need not preserve the chosen Hermitian negation. The invariant just stated uses unitary changes and does not assume that a transformed family still belongs to the original finite matrix alphabet.

\begin{corollary}[Stability under changes retaining a generating configuration]\label{cor:stability}
Let \(\mathcal G\) be either six-ray certificate in Theorems~\ref{thm:lattice} and~\ref{thm:global}. If a collection \(\mathcal K\) of \(F\)-defined subspaces satisfies
\[
 \mathcal G\subseteq\mathcal K\subseteq\mathcal L_F,
\]
then its generated ortholattice in \(\CC^4\) is exactly \(\mathcal L_F\).
\end{corollary}
\begin{proof}
The six rays already generate every member of \(\mathcal L_F\) by meets and joins. Conversely \(\mathcal L_F\) is closed under these operations and Hermitian negation. These two inclusions prove the claim.
\end{proof}
Thus matrix ingredients or pairings may be replaced, added or removed without changing the resulting logic whenever their kernels remain \(F\)-defined and retain one of the displayed generating configurations. In particular, matrices with entries in \(F\) have \(F\)-defined kernels. This is a sufficient criterion for exact equality in fixed coordinates; it is not a claim of stability under arbitrary numerical perturbations.

The invariant is not complete even for configurations of exact kernels. The Pauli--Cartan collection has only nonzero lines, whereas the Hadamard--Pauli collection also has five planes. No unitary can carry one exact-kernel collection onto the other, since it preserves dimensions. Nevertheless both generate the same embedded \(\mathcal L_F\), and, by Proposition~\ref{prop:rational-projection}, the same Gaussian-rational orthogonal projections under logical operations. Disjointness of the two sets of \(M\)-labels is an additional fact about the matrix ingredients, rather than the reason for this inequivalence.

\paragraph{What equality of the logics says about formulas.}
In the language of Section~\ref{sec:axioms}, every assignment of propositional variables in one generated algebra is also an assignment in the other, since both algebras are the same embedded \(\mathcal L_F\). Evaluation therefore agrees for every formula, by induction on its construction. Consequently the two algebras have the same valid formulas, valid equations and order consequences in that language. This statement does not equate the original matrix-labeled propositions: naming a particular kernel as a distinguished constant retains extra information. Table~\ref{tab:plane-questions} exhibits precisely such a distinction between being a single initial proposition and being obtainable as a compound one.

\section{Quantum logic for a fixed Hadamard matrix}\label{sec:local}
In the subspace semantics of \cite{bvn} the proposition for a pair \((H,M)\) is \(Hx=Mx\). Fix \(H\), let \(W_H=\sum_{M\in\UU}\ker(H-M)\), and close the kernels under sums, intersections and relative negation \(L\mapsto W_H\cap L^\perp\). This choice of unit \(W_H\) parallels the root plane in the Hadamard--Cartan problem (Section~\ref{sec:hc}). The 32 tensors contribute only zero by Theorem~\ref{thm:norm}.

\begin{theorem}\label{thm:planar}
Among the 768 labeled \(H\)'s the multiplicities of \(\dim W_H=0,1,2,3,4\) are \(80,242,270,130,46\), respectively. For the 270 planar supports, the complete list of relative logics is
\[
\begin{array}{lrr}
\text{relative lattice}&\text{number of elements}&\text{number of }H\\ \hline
\text{four-element Boolean lattice }(MO_1)&4&110\\
MO_2&6&100\\
MO_3&8&60
\end{array}
\]
In all 60 realizations of \(MO_3\) the three orthogonal pairs give mutually unbiased bases of the complex plane.
\end{theorem}
\begin{proof}
For each block word with four nonzero letters, the system in Theorem~\ref{thm:norm} has two columns. Rank one gives a ray by lifting a null vector via \(u\mapsto(u,Tu)\), and rank zero gives the graph of \(T\). For each \(H\), identify equal rays by normalizing their first nonzero coordinate. The graphs have canonical bases given by the images of the two coordinate vectors under \(u\mapsto(u,Tu)\). Concatenating these bases and taking the rank gives \(\dim W_H\).

By Section~\ref{sec:mo-definition}, a planar logic is determined by its complementary pairs of rays. In dimension two, let \(r\) be the number of distinct raw kernel rays and \(p\) the number of unordered orthogonal pairs among them. Completing each ray by its unique orthogonal ray gives \(k=r-p\) complementary pairs. Any two distinct rays have meet zero and join \(W_H\), so the closure has exactly \(2k+2\) elements. The enumeration gives the three rows above. For \(k=3\), every distinct nonorthogonal raw pair has squared normalized inner product \(1/2\). Taking either orthogonal partner replaces this number by \(1-1/2\), proving mutual unbiasedness. The supplied tables list every fixed \(H\); all tests use Gaussian-rational arithmetic.
\end{proof}

The familiar Sylvester \(H_2\otimes H_2\) yields the first row: the two kernel rays in Section~\ref{sec:hp} are already perpendicular. For \(MO_2\) the squared overlap for the two generating bases can differ despite lattice isomorphism. In 72 cases the raw nonorthogonal pairs have squared overlap \(1/2\), and in 28 it is \(1/4\) (orthogonal partners give \(3/4\)). In support dimensions zero and one the relative closure is respectively the one-element and two-element lattice. We give the support dimensions and raw kernels for the 176 higher-dimensional cases; individual ortholattice types in those cases remain to be classified.

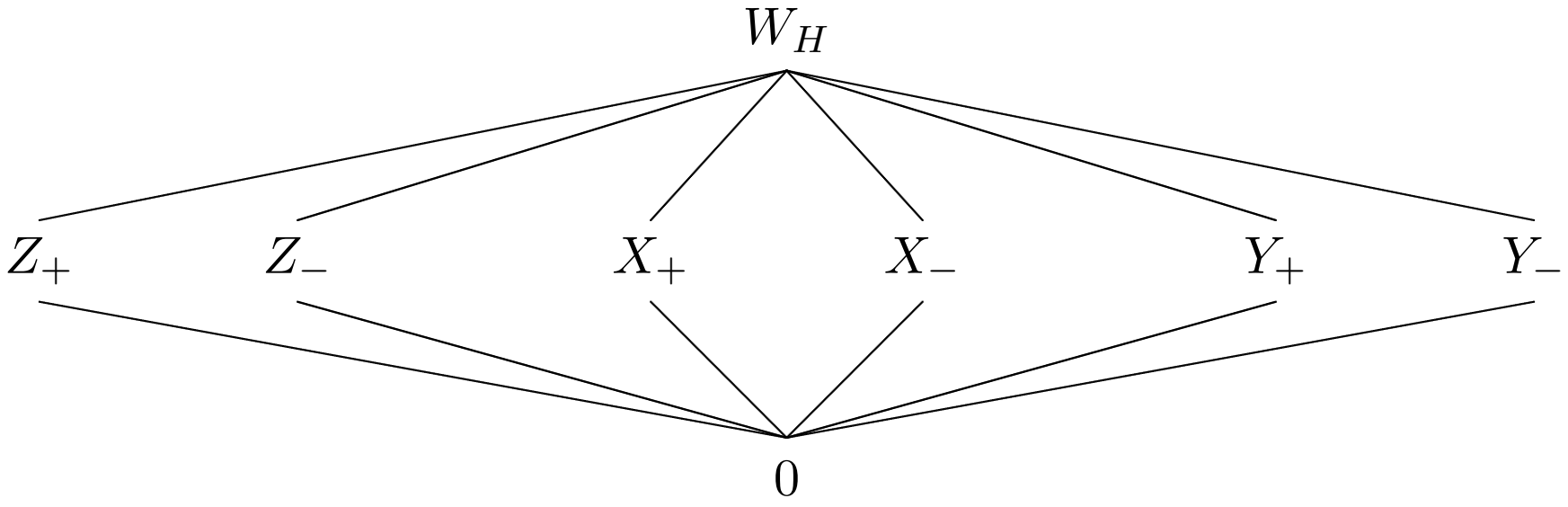
\begin{figure}[htbp]
\centering\setlength{\unitlength}{1mm}
\begin{picture}(130,39)
\put(65,35){\makebox(0,0){$W_H$}}
\put(65,2){\makebox(0,0){$0$}}
\qbezier(65,32)(37.5,26.5)(10,21)
\put(10,18){\makebox(0,0){$Z_+$}}
\qbezier(10,15)(37.5,10)(65,5)
\qbezier(65,32)(47.0,26.5)(29,21)
\put(29,18){\makebox(0,0){$Z_-$}}
\qbezier(29,15)(47.0,10)(65,5)
\qbezier(65,32)(60.0,26.5)(55,21)
\put(55,18){\makebox(0,0){$X_+$}}
\qbezier(55,15)(60.0,10)(65,5)
\qbezier(65,32)(70.0,26.5)(75,21)
\put(75,18){\makebox(0,0){$X_-$}}
\qbezier(75,15)(70.0,10)(65,5)
\qbezier(65,32)(83.0,26.5)(101,21)
\put(101,18){\makebox(0,0){$Y_+$}}
\qbezier(101,15)(83.0,10)(65,5)
\qbezier(65,32)(92.5,26.5)(120,21)
\put(120,18){\makebox(0,0){$Y_-$}}
\qbezier(120,15)(92.5,10)(65,5)
\end{picture}
\caption{The eight propositions in a planar $MO_3$. Edges record inclusion. The $+$ and $-$ rays of each displayed basis are orthogonal partners. The following example identifies these labels with the three Pauli eigenbases for a particular $H$.}
\end{figure}

\subsection{An explicit eight-element example}
Consider the single labeled Hadamard matrix and support plane
\[
 H_*=\begin{pmatrix}1&1&1&1\\1&-1&-1&1\\1&-1&1&-1\\1&1&-1&-1\end{pmatrix},
 \qquad W_*=\{(a,b,a,-b)^{\mathsf T}:a,b\in\CC\}.
\]
Write \(u=(1,0,1,0)^{\mathsf T}, v=(0,1,0,-1)^{\mathsf T}\). The block word \(\mathtt{ZIIZ}\) has all of \(W_*\) as kernel of \(H_*-M\). The words \(\mathtt{IIII},\mathtt{ZIXZ},\mathtt{ZXIZ},\mathtt{ZIYZ},\mathtt{ZYIZ}\) realize, respectively, \([u],[u+v],[u-v],[u+\ii v],[u-\ii v]\). These are the five distinct raw rays. The relative negation of \([u]\) supplies \([v]\). In the orthonormal coordinates \(u/\sqrt2,v/\sqrt2\), the resulting three complementary pairs are the eigenbases of \(Z,X,Y\). They give the same abstract \(MO_3\) as the six \(G_2\) lines of Section~\ref{sec:hc}. Their metric geometry differs: two distinct short \(G_2\) lines have squared overlap \(1/4\), while here every nonorthogonal pair has squared overlap \(1/2\). On \(W_*\), projections onto two nonorthogonal distinct rays already generate \(M_2(\CC)\).

\section{Changing the generators or the support}\label{sec:logic}
\subsection{The signed tensors alone in the Cartan equation}
\begin{theorem}\label{thm:tensorlogic}
Let \(S\) be the three-dimensional span of the tensor kernel directions. Closing the tensor kernels under all three logical operations in \(S\) gives precisely the complex realizations of the rational subspaces in the basis
\[
 a=(1,1,1,0)^{\mathsf T},\quad b=(1,1,0,1)^{\mathsf T},\quad
 c=(0,1,1,1)^{\mathsf T}.
\]
In particular the tensor logic is countably infinite. The eight subset spans of these basis vectors describe only its meet--join sublattice generated before orthogonal negation is allowed.
\end{theorem}
\begin{proof}
The Gram matrix has diagonal \(3\) and off-diagonal \(2\). Orthogonal negation in this basis therefore preserves rationality. On the other hand,
\[
        \neg_S([b]\vee[c])=[5a-2b-2c].
\]
Its three coefficients are nonzero, so it completes the three coordinate points to a rational projective frame. Rescaling the three axes by \(5,-2,-2\) gives the standard frame in the projective plane. The addition, multiplication, negation and reciprocal constructions in the proof of Theorem~\ref{thm:lattice}, applied to the axis unit, now construct every rational scalar. They generate all rational points and their spans in \(S\).
\end{proof}
If negation is taken in \(\CC^4\), the full lattice generated by the tensor kernels is the product of this relative logic with the two-element lattice \(\{0,S^\perp\}\). Every generator splits along \(S\oplus S^\perp\), and splitting is preserved by all three operations. Conversely \(S\) is the join of the three lines, its ambient negation gives \(S^\perp\), and relative negation is recovered by intersecting with \(S\).

\paragraph{The block logic.}
For the block family the support is \(\CC^4\) and Theorem~\ref{thm:lattice} already gives \(\mathcal L_F\) using only joins and meets. Hermitian negation preserves this lattice since \(F=\QQ(\ii)\) is closed under conjugation. If \(U\subseteq V\), orthogonal decomposition gives \(V=U\vee(V\wedge U^\perp)\). All three terms are \(F\)-defined. This is the orthomodular law. The modular law holds for all vector subspaces.

\subsection*{A planar copy of \(MO_3\) and a global obstruction}
In the plane \(W=\Span_\CC(e_1,e_2)\), \(\mathcal L_F\) contains the six rays
\[
    [e_1],\ [e_2],\quad [e_1+e_2],\ [e_1-e_2],\quad
    [e_1+\ii e_2],\ [e_1-\ii e_2].
\]
These are the three contexts of Section~\ref{sec:mo-definition} with \(u=e_1,v=e_2\). Each displayed pair is complementary in \(W\). Together with \(0,W\) these rays form a copy of \(MO_3\) in the interval \([0,W]\) with relative negation. Other rays of that interval lie outside the eight-element copy. It comprises three four-element Boolean subalgebras sharing their bounds. Distributivity fails: for rays \(A,B,D\) from three different pairs,
\(A\wedge(B\vee D)=A\) whereas \((A\wedge B)\vee(A\wedge D)=0\).
In the Hadamard--Cartan model (Section~\ref{sec:hc}) all six directions occur directly as kernels in one plane. Here the six displayed directions are available after lattice generation.

There is also a logical distinction between this finite configuration and the full block logic. On \(MO_3\), a two-valued assignment additive on orthogonal alternatives can choose one ray from each complementary pair. On \(\mathcal L_F\), no assignment with \(v(0)=0,\ v(\CC^4)=1\) can respect every Boolean context. To see this, use the Peres--Mermin square \cite{mermin,peres}, abbreviating \(A\otimes B\) by \(AB\):
\[
       \begin{array}{ccc}
       XI&IX&XX\\ IZ&ZI&ZZ\\ XZ&ZX&YY
       \end{array}
\]
Each entry is a Hermitian involution. Its spectral projections and the joint eigenspaces of each commuting triple are \(F\)-defined. A two-valued assignment on the projections would select one joint eigenspace in each triple and give each observable a context-independent sign. The three row products and the first two column products are \(+I_4\); the last column product is \(-I_4\). Multiplying the six sign constraints counts each observable twice and gives a contradiction. The parity argument is classical. Its application here follows from the kernel-generation theorem.

\paragraph{Projection algebra.}
For each of the Pauli--Cartan and pooled Hadamard--Pauli comparisons, the projections onto the exact kernels generate \(M_4(\CC)\) as a unital \(C^*\)-algebra. Indeed Proposition~\ref{prop:operator-logic} puts every logically generated projection in that algebra. Theorems~\ref{thm:lattice} and~\ref{thm:global} therefore supply the projections onto \([e_i]\) and \([e_i+e_j]\). For \(i\ne j\), writing \(E_{ij}\) for a matrix unit,
\[
 P_{[e_i]}P_{[e_i+e_j]}P_{[e_j]}=\tfrac12E_{ij}.
\]
Together with the diagonal projections these give every matrix unit. The two constructions thus agree both in their generated logic and in this larger algebra. The distinction between the two closures matters: the logical closure consists of the countably many \(F\)-defined projections, whereas the full projection lattice of \(M_4(\CC)\) is uncountable.

\section{Comparing ingredients through their generated logic}
The three comparisons begin with different choices of matrix ingredients and apply the same procedure: take differences, extract their coincidence projections, and close under the logical operations. Here a ``logic'' means the algebra of propositions, with the interpretation, connectives and axioms given in Section~\ref{sec:logic-background}. The resulting ortholattice gives a unitary invariant of this construction. In the two Pauli comparisons its equality is realized in the original coordinates, and Corollary~\ref{cor:stability} gives an explicit condition under which further changes of ingredients preserve it.
We return to the plane \(P=\{(a,b,a,b):a,b\in\CC\}\) in Table~\ref{tab:plane-questions}. Section~\ref{sec:hp} gives a single pair \(H,M\) for which \(P=\ker(H-M)\). To construct the same plane from Pauli--Cartan solution lines, put \(e=(1,1,1,1)\). Each of the five vectors below spans a Pauli--Cartan solution line listed in Table~\ref{tab:all}. Taking spans gives two hyperplanes,
\[
\begin{aligned}
 U&=\Span_{\CC}\{e,(1,1,0,1),(0,1,1,1)\} &&=\{x:x_2=x_4\},\\
 V&=\Span_{\CC}\{e,(1,2,2,1),(1,1,2,0)\} &&=\{x:x_1+x_2=x_3+x_4\}.
\end{aligned}
\]
In \(U\cap V\), substituting \(x_2=x_4\) into the second equation gives \(x_1=x_3\). Conversely, every \((a,b,a,b)\) satisfies both equations. Thus \(U\cap V=P\). Both generated lattices contain this plane. Knowing which subspaces occur as exact kernels tells us which family can produce it with a single matrix pair.

\paragraph{Scope.}
The pooling of \(H\)'s in the comparison theorem is essential. The classification of relative logics on individual supports of dimensions three and four remains open here. Saniga, Planat and Pracna \cite{pauli} use Pauli observables to encode commutation by finite geometry. Our generators are specified instead by linear coincidence equations. The abstract projective constructions are classical; the results here identify which concrete kernels realize them and how different sets of matrix labels lead to the same embedded subspaces. Likewise, the bounded-operator identities, spectral projections and unitary covariance used here are standard. Their role is to connect the prescribed matrix ingredients to a common language of propositions. The concrete contributions are the comparison of the exact kernels, the two minimum six-ray realizations under meet and join of the same embedded logic, and the fixed-\(H\) planar classification. Positive spectra further distinguish how matrices disagree away from a coincidence space, suggesting a finer comparison beyond the invariant considered here. The Hadamard conjecture asks about existence at every positive order divisible by four \cite{horadam}; Egan et al. verify examples at the last twelve previously open orders below 2,000 \cite{egan}. The coincidence question starts once a sign Hadamard is given. Indeed, at any order \(n>1\) an unscaled sign Hadamard has no nonzero coincidence vector with a unitary operator, by their norms on that vector. For \(H/\sqrt n\), coincidence with a unitary \(U\) is instead the fixed space of \(U^*H/\sqrt n\). The scaling therefore matters even at an order where existence is settled.

\paragraph{Reproducibility and related work.} The accompanying archive provides Python programs and exact incidence tables for the coincidence-space calculations. The file \texttt{README.txt} specifies the reproduction order. Matrix products, ranks and projective coordinates in the comparison can be checked over Gaussian integers or rationals. The additional script \texttt{operator\_checks.py} checks the explicit projection formulas, the six-ray witnesses, a unitary transport and the example \(H_0=2I_4-J_4\) in exact arithmetic; it supplements the proofs of the general operator statements. The script \texttt{logic\_checks.py} exhaustively checks the displayed lattice, complement and modular laws in \(MO_1,MO_2,MO_3\), verifies distributivity only in \(MO_1\), and checks the concrete planar realizations and the superposition example. The finite-field multiplicative orders of \(H-M\) are studied in the separate manuscript \cite{arithmetic}, submitted to \emph{Discrete Mathematics Letters}.

\paragraph{Acknowledgements.}
The questions about the shift by the Cartan matrix, the comparison of the independent-block and tensor constructions, and the common logic of coincidence spaces grew from the author's investigation of Hadamard matrices. The interpretation of generated logics as invariants comparing matrix ingredients, and the emphasis on their bounded difference operators, were also proposed by the author. OpenAI's ChatGPT assisted with computations, code, verification routines, organization and English drafting. The author takes responsibility for the mathematics, code, citations and text.
\clearpage
\appendix
\section{Catalogue of exact Pauli--Cartan rays}
A word \(ABDE\) specifies the top row of blocks \(A,B\) and the bottom row \(D,E\). A signed two-letter word specifies a tensor. Each vector shown denotes the line through its transpose.
\begin{table}[!ht]\centering\small
\caption{Pauli--Cartan coincidence directions and their multiplicities. A dash denotes absence. The last column gives one block realizing each block direction.}\label{tab:all}
\renewcommand{\arraystretch}{1.00}
\begin{tabular}{@{}lcrrl@{}}\toprule
Direction & Tensor & \(\#\PPa\) & \(\#\BB\) & Block witness\\ \midrule
$(1,1,1,0)$ & $+XZ$ & 1 & 3 & \texttt{OZZO} \\
$(1,1,0,1)$ & $-YY$ & 1 & 0 & -- \\
$(0,1,1,1)$ & $-ZX$ & 1 & 0 & -- \\
$(1,1,1,1)$ & -- & 0 & 8 & \texttt{OZOI} \\
$(3,3,3,1)$ & -- & 0 & 1 & \texttt{OZOZ} \\
$(1,1,2,0)$ & -- & 0 & 2 & \texttt{ZOZI} \\
$(3,3,4,2)$ & -- & 0 & 1 & \texttt{ZOZX} \\
$(2,1,1,1)$ & -- & 0 & 2 & \texttt{ZZOI} \\
$(6,3,3,1)$ & -- & 0 & 1 & \texttt{ZZOZ} \\
$(4,2,2,3)$ & -- & 0 & 1 & \texttt{ZZXO} \\
$(1,2,2,1)$ & -- & 0 & 1 & \texttt{OOZX} \\
$(1,2,3,0)$ & -- & 0 & 2 & \texttt{OOZI} \\
$(2,4,3,0)$ & -- & 0 & 1 & \texttt{OXZO} \\
$(3,2,1,1)$ & -- & 0 & 2 & \texttt{ZIOO} \\
$(1,1,1-\ii,1+\ii)$ & -- & 0 & 2 & \texttt{ZOYI} \\
$(3,3,3-\ii,3+\ii)$ & -- & 0 & 1 & \texttt{ZOYX} \\
$(2,2+2\ii,1+\ii,1+\ii)$ & -- & 0 & 1 & \texttt{YOOO} \\
$(2,1+\ii,1+\ii,1+\ii)$ & -- & 0 & 2 & \texttt{ZYOI} \\
$(2,1-\ii,-2\ii,1+\ii)$ & -- & 0 & 1 & \texttt{ZXYI} \\
$(2,1,1,1+\ii)$ & -- & 0 & 1 & \texttt{ZZYX} \\
$(5,4+3\ii,6+2\ii,3+\ii)$ & -- & 0 & 1 & \texttt{ZYZX} \\
$(10,6+3\ii,5,3+4\ii)$ & -- & 0 & 1 & \texttt{ZYOY} \\
$(1,\ii,2\ii,1+\ii)$ & -- & 0 & 1 & \texttt{ZYXI} \\
\bottomrule\end{tabular}
\end{table}


\clearpage
\begin{thebibliography}{99}\footnotesize\setlength{\itemsep}{1pt}\setlength{\parsep}{0pt}\setlength{\parskip}{0pt}
\bibitem{bvn} G. Birkhoff and J. von Neumann, The logic of quantum mechanics, \emph{Ann. of Math.} (2) \textbf{37} (1936), 823--843. \doi{10.2307/1968621}.
\bibitem{chajda-langer} I. Chajda and H. L\"anger, Orthomodular lattices that are horizontal sums of Boolean algebras, \emph{Comment. Math. Univ. Carolin.} \textbf{61}(1) (2020), 11--20. \doi{10.14712/1213-7243.2020.003}.
\bibitem{czedli} G. Cz\'edli, Generating subspace lattices, their direct products, and their direct powers, \emph{Acta Sci. Math. (Szeged)} \textbf{91} (2025), 23--55. \doi{10.1007/s44146-024-00145-7}.
\bibitem{egan} R. Egan, I. Kotsireas, S. London and P. \'O Cath\'ain, Recent progress in the construction of Hadamard matrices, \href{https://arxiv.org/abs/2610.27175v2}{arXiv:2610.27175v2} (2026).
\bibitem{horadam} K. J. Horadam, \emph{Hadamard Matrices and Their Applications}, Princeton University Press, Princeton, 2007.
\bibitem{arithmetic} T. Inou\'e, \emph{Finite-field orders of Hadamard--Pauli differences}. Manuscript submitted to \emph{Discrete Mathematics Letters}, 2026.
\bibitem{kernel} T. Inou\'e, \emph{Spectra and octonionic symmetries of Hadamard matrices shifted by the Cartan matrix of type \(D_4\)}. Preprint, version 3.1, November 2026.
\bibitem{vonstaudt} L. K\"uhne, R. Pendavingh and G. Yashfe, Von Staudt constructions for skew-linear and multilinear matroids, \emph{Combinatorial Theory} \textbf{3}(1) (2023), Article 16. \doi{10.5070/C63160429}.
\bibitem{mermin} N. D. Mermin, Simple unified form for the major no-hidden-variables theorems, \emph{Phys. Rev. Lett.} \textbf{65} (1990), 3373--3376. \doi{10.1103/PhysRevLett.65.3373}.
\bibitem{nielsen-chuang} M. A. Nielsen and I. L. Chuang, \emph{Quantum Computation and Quantum Information}, 10th anniversary ed., Cambridge University Press, Cambridge, 2010.
\bibitem{penrose} R. Penrose, A generalized inverse for matrices, \emph{Proc. Cambridge Philos. Soc.} \textbf{51} (1955), 406--413. \doi{10.1017/S0305004100030401}.
\bibitem{peres} A. Peres, Incompatible results of quantum measurements, \emph{Phys. Lett. A} \textbf{151} (1990), 107--108. \doi{10.1016/0375-9601(90)90172-K}.
\bibitem{pauli} M. Saniga, M. Planat and P. Pracna, Projective ring line encompassing two-qubits, \emph{Theoret. Math. Phys.} \textbf{155} (2008), 905--913. \doi{10.1007/s11232-008-0076-x}.
\end{thebibliography}
\end{document}